\documentclass[10pt,twoside]{article}
\usepackage[T1]{fontenc}
\usepackage{textcomp}
\usepackage{mathrsfs}
\usepackage{amsmath}
\usepackage{amssymb}
\usepackage{fancyhdr}
\usepackage{latexsym}
\usepackage{bbding}
\usepackage{mathrsfs}
\usepackage{wasysym}
\usepackage{cite}
\usepackage{multicol,graphics}
\usepackage{xcolor}

\RequirePackage{times}

\def\XXint#1#2#3{{\setbox0=\hbox{$#1{#2#3}{\int}$ }
\vcenter{\hbox{$#2#3$ }}\kern-.6\wd0}}

\newtheorem{theorem}{Theorem}[section]
\newtheorem{lemma}[theorem]{Lemma}

\newtheorem{definition}[theorem]{Definition}

\numberwithin{equation}{section}
\newenvironment{proof}[1][Proof]{\noindent\textbf{#1.} }{\hfill $\Box$}

\allowdisplaybreaks[4]
\makeatletter
\begin{document}

\title{Logarithmically improved blow-up criteria for the three-dimensional incompressible Navier-Stokes-Landau-Lifshitz system with Dzyaloshinskii-Moriya interaction and $V$-flow}
\author{Hongyu Lu, Jihong Zhao\footnote{Email addresses: hongyulu2001@163.com, jihzhao@163.com.}\\
[0.2cm] {\small School of Mathematics and Information Science, Baoji University of Arts and Sciences,}\\
[0.2cm] {\small  Baoji, Shaanxi 721013,  China}}
\date{\today}
\maketitle

\begin{abstract}
In this paper, we establish two logarithmically improved blow-up criteria for local strong solutions to the three-dimensional incompressible Navier-Stokes-Landau-Lifshitz system with Dzyaloshinskii-Moriya interaction and $V$-flow. Let $T_*$ be the maximal existence time of a local strong solution $(u,d)$. We prove that, if  $T_* < +\infty$, then
\begin{align*}
\int_{0}^{T_*} \frac{\|\nabla_h u^h\|_{\dot{B}^{0}_{\infty,\infty}} + \|\nabla d\|_{\dot{B}^{0}_{\infty,\infty}}^2}{\sqrt{1 + \log(1 + \|\nabla u\|_{\dot{B}^{0}_{\infty,\infty}} + \|\nabla d\|_{\dot{B}^{0}_{\infty,\infty}})}} dt = \infty,
\end{align*}
and, for every $0\leq r\leq 1$,
\begin{align*}
\int_{0}^{T_*} \frac{\|\nabla_h u^h\|_{\dot{B}^{-r}_{\infty,\infty}}^{\frac{4}{3-2r}} + \|\nabla d\|^{2}_{\dot{B}^{0}_{\infty,\infty}}}{\sqrt{1 + \log(1 + \|\nabla u\|_{\dot{B}^{0}_{\infty,\infty}} + \|\nabla d\|_{\dot{B}^{0}_{\infty,\infty}})}} dt = \infty.
\end{align*}
Here $ u^h = (u^1, u^2, 0)$ and $\nabla_h = (\partial_1, \partial_2, 0) $ denote the horizontal velocity components and the horizontal gradient, respectively. Consequently, the finiteness of either corresponding logarithmically weighted integral prevents finite-time blow-up and guarantees the smooth continuation of the solution.
\end{abstract}

\smallskip


\section{INTRODUCTION}
In this paper, we investigate the finite-time blow-up of local strong solutions to the following dissipative fluid-magnetization system, which couples the three-dimensional incompressible Navier-Stokes (NS) equations with the Landau-Lifshitz-Gilbert  (LLG) equations incorporating the Dzyaloshinskii-Moriya (DM)  interaction and  $V$-flow:
\begin{equation}\label{NSLL}
\begin{cases}
\partial_t u\ + u \cdot \nabla u + \nabla P = \nu \Delta u - \lambda \nabla \cdot (\nabla d \odot  \nabla d),\\
\nabla \cdot u = 0,\\
\partial_t d + u \cdot \nabla d + \alpha d \times (\Delta_V d + \nabla \times d) + \beta d \times (d \times (\Delta_V d + \nabla \times d)) = d \times f,
\end{cases}
\end{equation}
with  the initial conditions
\begin{align}\label{initial conditions}
u|_{t=0} = u_0(x), \ \ \ d|_{t=0}=d_0(x), \ \ \ \  |d_0(x)| = 1,
\end{align}
and far field behaviors
\begin{align}\label{far field behaviors}
u \to 0, \quad d \to \bar{d} \quad \text{as} \quad |x| \to \infty.
\end{align}
Here $u  :\mathbb{R}^3\times\mathbb{R}_+\rightarrow \mathbb{R}^3$ and $P: \mathbb{R}^3\times\mathbb{R}_+\rightarrow  \mathbb{R}$ denote the velocity field and pressure of the incompressible viscous fluid, respectively, whereas $d :\mathbb{R}^3\times\mathbb{R}_+\rightarrow \mathbb{S}^2$ denotes the magnetization field satisfying the Heisenberg constraint $|d| = 1$. The vector field $V=V(x)$ is assumed to be smooth and time-independent. The V-Laplacian $\Delta_V$ is defined by
\begin{align*}
\Delta_V d = \Delta d + \nabla_V d = \Delta d + V \cdot \nabla d.
\end{align*}
The term $d \times (\nabla \times d)$ is the DM interaction, and the term $\nabla \cdot (\nabla d \odot  \nabla d)$ is the super-critical term which is shorthand for $\nabla \cdot ((\nabla d )^T\nabla d)$,  and we can rewrite it as
\begin{align}\label{super-critical term}
\nabla \cdot (\nabla d \odot \nabla d)=\nabla \cdot ((\nabla d )^T\nabla d)
= \Delta d \cdot \nabla d+\frac{1}{2}\nabla \left(|\nabla d|^2 \right).
\end{align}
The positive constants $\nu$ and $ \lambda$ represent the shear viscosity and the coupling between kinetic and potential energy. The Gilbert damping coefficient
$\beta$ is associated with the gyroscopic ratio, and the torque characterized by $\alpha$ is typically non-adiabatic, indicating its
strength. $\bar{d}$ is the fixed unit constant vector.
\smallbreak

The coupled system \eqref{NSLL} integrates the incompressible NS equations with the LLG equations, embedding the DM interaction and $V$-flow in a strongly coupled framework, which is capable of describing the dispersive theory of
magnetization of ferromagnets. Both the DM interaction and the $V$-flow term have important physical interpretations in the LLG dynamics. The DM interaction is an antisymmetric exchange interaction induced by spin-orbit coupling and arises in ferromagnetic materials lacking inversion symmetry, see \cite{KMV19, KP15}. The $V$-flow term accounts for dissipative effects associated with, for instance, spin relaxation and energy dissipation. Accordingly, the resulting model incorporates both spin-orbit-induced interactions and dissipative mechanisms within a coupled fluid-magnetization framework.  By including both the DM interaction and $V$-flow in the LLG equations, we obtain a comprehensive model capable of capturing the essential physics of magnetic materials exhibiting spin-orbit coupling and dissipative effects.
\smallbreak

The Landau-Lifshitz equations, which constitute a cornerstone of micromagnetics, have long been used to describe the precessional dynamics of magnetization in ferromagnetic materials. In 1935, these equations were first introduced in \cite{LL35} through a foundation of phenomenological reasoning, aimed at exploring the dispersive theory of magnetization in ferromagnets. In 1955, Gilbert \cite{G55} formulated an enhanced version of the Landau-Lifshitz equations, referred to as the LLG equations, which incorporates a dissipative term. In 1985, Visintin \cite{V85} proved the existence of weak solutions for the Landau-Lifshitz equations with magnetostrictive effects. Subsequently, Sulem and Bardos\cite{SSB86} established the continuum limit of a cubic lattice of classical spins, demonstrated the existence of weak solutions to the limiting equations and analyzed regularity properties of weak solutions. In 1993, Guo and Hong \cite{GH93} applied harmonic map techniques to prove global existence, uniqueness, and partial regularity results of weak solutions for the 2D Landau-Lifshitz equations. This was complemented by Chen, Ding and Guo \cite{CDG98}, who proved that the weak solutions with finite energy must be Chen-Struwe solutions, thereby ensuring the uniqueness of weak solutions. Recently, Melcher\cite{M12} established global existence, uniqueness, and asymptotic behavior of smooth solutions to the LLG equations in dimensions $n\geq3$. Wang and Guo \cite{WG24}, using the energy estimates and high-order regularity, established the global existence of smooth solutions for the incompressible LLG equations with DM interaction and $V$-flow terms in two-dimensional torus or $\mathbb{R}^2$. Qiu, Chen and Wang \cite{QCW25} proved the existence of locally very regular solutions to the LLG equations with DM interaction and $V$-flow terms provided the initial data satisfying high-order homogeneous Neumann compatibility conditions at the boundary.
\smallbreak

Observe that if the magnetization field $d\equiv\bar{d}$, the system \eqref{NSLL} reduces to the classical three-dimensional incompressible NS equations
\begin{equation}\label{NS}
\begin{cases}
\partial_t u + (u \cdot \nabla) u - \nu \Delta u + \nabla P = 0, \\
\nabla \cdot u = 0, \\
u|_{t=0} = u_0.
\end{cases}
\end{equation}
In 1934, Leray\cite{L34} established global existence of weak solution of \eqref{NS}, and proved that this weak solution is actually smooth provided that the initial data is small enough. However, without such smallness condition imposed on initial data, whether the corresponding local smooth solutions can be extended to the global one is the significant open problem (see \cite{L02}). The well-known Prodi-Serrin conditions (cf. \cite{P59, Serrin62}) showed that if the solution $u$ of \eqref{NS} satisfies
\begin{equation}\label{prodi-serrin condition}
\int_0^T\|u(t)\|_{L^p}^qdt<\infty\ \ \ \text{with}\ \ \ \frac{2}{q} + \frac{3}{p} \leq 1\ \  \text{and}\ \ 3<p\leq\infty,
\end{equation}
then $u$ can be smoothly extended beyond $T$. This well-known Prodi-Serrin criteria \eqref{prodi-serrin condition} was then extended and improved by Giga \cite{G86} and  Struwe \cite{S07}, and the marginal case $u\in L^{\infty}(0,T;L^{3}(\mathbb{R}^{3}))$ was addressed by Escauriaza, Seregin and \v{S}ver\'{a}k  \cite{ESS03}. Later on,  Beir\~{a}o da
Veiga \cite{B95} showed that if the gradient of the velocity satisfies
\begin{align}\label{eq1.4}
\int_{0}^{T}\|\nabla u(\cdot,t)\|_{L^{p}}^{q}dt<\infty\ \text{ with
}\ \frac{2}{q}+\frac{3}{p}= 2\ \ \text{ and }\ \ \frac{3}{2}<p\leq \infty,
\end{align}
then $u$ can be smoothly extended beyond $T$. Beale, Kato and Majda in their celebrated work \cite{BKM84} showed that for the Euler equations, by using the logarithmic Sobolev inequality, if the smooth solution $u$ blows up at the time $ t = T_{*}$, then
\begin{equation}\label{BKM}
\int_0^{T_{*}} \| \omega (\cdot, t) \|_{L^\infty}  dt = \infty,
\end{equation}
where $ \omega = \nabla \times u $ denotes the vorticity. This result still holds for the NS equations \eqref{NS}, which was later improved by Kozono and Taniuchi \cite{KT00} and Kozono, Ogawa and Taniuchi \cite{KOT02} to the following two criteria:
\begin{equation}\label{BKM in BMO and Besov space}
\int_0^{T_{*}} \| \omega (\cdot, t) \|_{BMO}  dt = \infty ,\ \ \ \ \int_0^{T_{*}} \| \omega (\cdot, t) \|_{\dot{B}^0_{\infty,\infty}}  dt = \infty.
\end{equation}
In 2005, Montgomery-Smith \cite{MS05}  introduced the logarithmically improved regularity criterion of \eqref{prodi-serrin condition} and proved that if
\begin{equation}\label{log prodi-serrin condition}
\int_0^{T}\frac{\|u(t)\|_{L^p}^q}{1+\ln(e+\|u(t)\|_{L^p})} dt < \infty \ \ \ \text{with}\ \ \ \frac{2}{q} + \frac{3}{p} \leq 1\ \  \text{and}\ \ 3<p\leq\infty.
\end{equation}
then $u$ can be smoothly extended beyond $T$.
Since then, many interesting Log-type regularity criteria were proposed to guarantee the regularity of weak solutions or to control the breakdown of the local smooth solutions. Fan et al \cite{FJN11} established the log-type criterion of \eqref{BKM in BMO and Besov space} as
\begin{equation}\label{log bkm criterion by FJNZ}
\int_0^{T_{*}} \frac{\|\omega\|_{\dot{B}^0_{\infty,\infty}}}{\sqrt{1+\ln(e+\|\omega\|_{\dot{B}^0_{\infty,\infty}})}} dt =\infty.
\end{equation}
Guo and Gala \cite{GG11} proved the logarithmically improved criterion in terms of the Besov space $\dot{B}^{-1}_{\infty,\infty}$ as
\begin{equation}\label{log bkm criterion by  GG}
\int_0^{T_{*}} \frac{\|\nabla u\|_{\dot{B}^{-1}_{\infty,\infty}}^2}{\sqrt{1+\ln(e+\|\nabla u\|_{\dot{B}^0_{\infty,\infty}})}} dt=\infty.
\end{equation}
The above list of references is by no means exhaustive; we refer the reader to  \cite{BP21, LZ13, LZC12, ZG09}  for further results.
\smallbreak

By the vector cross product formula,  one has
\begin{equation*}
d\times(d\times \Delta d)=(d\cdot\Delta d)d-(d\cdot d)\Delta d.
\end{equation*}
If we additionally assume that $|d|=1$, then we have $d\cdot \partial_i d=0$  for all $1 \leq i \leq 3 $ and $d\cdot\Delta d=-|\nabla d|^2$. Thus
\begin{equation*}
d\times(d\times \Delta d)=-\Delta d-d|\nabla d|^2.
\end{equation*}
For simplicity, throughout this paper we assume that $\nu=\alpha=\beta=\lambda=1$ and $f=0$. Using the constraint $|d|=1$, we can rewrite the equations \eqref{NSLL} as
\begin{equation}\label{NSLL1}
\begin{cases}
\partial_t u\ + u \cdot \nabla u + \nabla P = \Delta u -  \nabla \cdot (\nabla d \odot\nabla d),\\
\nabla \cdot u = 0,\\
\partial_{t}d\!+\!u\cdot\nabla d\!+\!d\times(\Delta d\!+\!V\cdot\nabla d\!+\!\nabla\times d)\!+\!d\times (d\times(V\cdot\nabla d\!+\!\nabla\times d))=\Delta d\!+\!|\nabla d|^2d.
\end{cases}
\end{equation}
Obviously, if we do not consider the DM interaction and $V$-flow terms, then the system \eqref{NSLL1} exhibits a close structural resemblance to the following 3D viscous incompressible nematic liquid crystals flows:
\begin{equation}\label{flows of liquid crystals}
\begin{cases}
\partial_t u + (u \cdot \nabla) u - \nu \Delta u + \nabla P = -\lambda \nabla \cdot (\nabla d \odot \nabla d) , \\
\nabla \cdot u = 0 , \\
\partial_t d + (u \cdot \nabla) d = \gamma (\Delta d + |\nabla d|^2 d) , \\
(u, d)|_{t=0} = (u_0, d_0).
\end{cases}
\end{equation}
The system \eqref{flows of liquid crystals} was first introduced by Lin \cite{L89}, which is a simplified version of the Ericksen-Leslie model for
the hydrodynamics of the nematic liquid crystals.  Similarly, whether the local smooth solutions can develop finite-time singularities remains an open problem. Motivated by the BKM condition \eqref{BKM}, Huang and Wang \cite{HW12} established that BKM-type blow-up criterion for the system \eqref{flows of liquid crystals}. More precisely, they proved that, if $T_*$ is the maximal existence time and $ 0 < T_* < \infty $, then
\begin{equation}\label{HW}
\int_0^{T_*} (\|\omega\|_{L^\infty} + \|\nabla d\|_{L^\infty}^2) dt = \infty.
\end{equation}
Later on,  Liu and Zhao \cite{LZ14} extended \eqref{log bkm criterion by FJNZ} and \eqref{log bkm criterion by  GG} to the system \eqref{flows of liquid crystals} and proved that the following logarithmically improved blow-up criteria
\begin{equation}\label{log criterion by LZ1}
\int_{0}^{T_*} \frac{\|\omega\|_{\dot{B}^0_{\infty,\infty}} + \|\nabla d\|^2_{\dot{B}^0_{\infty,\infty}}}{\sqrt{1 + \ln(e + \|\nabla u\|_{\dot{B}^0_{\infty,\infty}} + \|\nabla d\|_{\dot{B}^0_{\infty,\infty}})}} dt= \infty
\end{equation}
and
\begin{equation}\label{log criterion by LZ2}
\int_{0}^{T_*} \frac{\|\nabla u\|^2_{\dot{B}^{-1}_{\infty,\infty}} + \|\nabla d\|^2_{\dot{B}^0_{\infty,\infty}}}{\ln(e + \|\nabla u\|_{\dot{B}^0_{\infty,\infty}} + \|\nabla d\|_{\dot{B}^0_{\infty,\infty}})} dt = \infty.
\end{equation}
Recently, Wang, Mu, Wang and Li\cite{WMW22} further refined  \eqref{log criterion by LZ1} and \eqref{log criterion by LZ2} and obtained the following two logarithmically improved blow-up criteria
\begin{equation}\label{WMW22 1}
\int_{0}^{T_*} \frac{\|\nabla_h u^h\|_{\dot{B}^{0}_{\infty,\infty}} + \|\nabla d\|^{2}_{\dot{B}^{0}_{\infty,\infty}}}{\sqrt{1 + \log(1 + \|\nabla u\|_{\dot{B}^{0}_{\infty,\infty}} + \|\nabla d\|_{\dot{B}^{0}_{\infty,\infty}})}} dt= \infty,
\end{equation}
and
\begin{equation}\label{WMW22 2}
\int_0^{T_*} \frac{\|\nabla_h u^h\|_{\dot{B}^{-r}_{\infty,\infty}}^{\frac{4}{3-2r}} + \|\nabla d\|^{2}_{\dot{B}^{0}_{\infty,\infty}}}{\sqrt{1 + \log(1 + \|\nabla u\|_{\dot{B}^{0}_{\infty,\infty}} + \|\nabla d\|_{\dot{B}^{0}_{\infty,\infty}})}} dt= \infty, \quad \text{with} \quad 0 \leq r \leq 1.
\end{equation}
For the nematic liquid crystal system \eqref{flows of liquid crystals}, if $(u,d,P)$ is a smooth solution, then for any $\eta>0$ the scaled triplet
\begin{equation}\label{scaling}
u_\eta(x,t)=\eta u(\eta x,\eta^2 t),\quad
d_\eta(x,t)=d(\eta x,\eta^2 t),\quad
P_\eta(x,t)=\eta^2 P(\eta x,\eta^2 t),\quad
\end{equation}
also solves \eqref{flows of liquid crystals}. This scaling invariance is lost for the system \eqref{NSLL1}. Indeed, the DM interaction term scales as
\begin{equation}\label{DMI scaling}
d_\eta\times(\nabla_x\times d_\eta) = \eta\,d\times(\nabla\times d)(\eta x,\eta^2 t),
\end{equation}
which is formally of lower order than the parabolic terms in the third equation of \eqref{NSLL1}, while the $V$-flow term involves the fixed time-independent vector field $V(x)$, which is not rescaled together with the solution. Consequently, the logarithmically improved criteria below are not obtained via a scaling argument for the system; the precession, DM interaction, and $V$-flow terms must be controlled directly, which is exactly the role of the estimates for $I_5,I_6,I_7$ and $J_5,J_6,J_7$ in Sections 3 and 4.
We refer the readers to see \cite{LY20, LW18, YW17, ZLL15} for more blow-up criteria of the system \eqref{flows of liquid crystals}.
\smallbreak

Notice that the NS equations \eqref{NS} is a subsystem of \eqref{NSLL}--\eqref{far field behaviors}, one cannot expect better results than for the NS equations \eqref{NS}.  As far as we know, the study of the system \eqref{NSLL}--\eqref{far field behaviors} was initiated by Fan, Gao and Guo \cite{FGG10}, where the authors proved that if the solution  satisfies
\begin{equation}\label{Fan-Gao-Wang101}
u\in L^{\frac{2}{1-r}}(0,T; \dot{\mathbb{X}}_r)\ \ \  \text{with}\ \ \ r\in(0,1), \ \ \  \nabla d\in L^2(0,T; \dot{B}^0_{\infty,\infty}(\mathbb{R}^3)) \ \ \ \text{or}\ \ \ \Delta d\in L^1(0,T; \dot{B}^0_{\infty,\infty}(\mathbb{R}^3)),
\end{equation}
then the solution $(u,d)$ can be smoothly extended beyond $T$, where $\dot{\mathbb{X}}_r$ is the multiplier space. Moreover, they also proved that if
\begin{equation}\label{Fan-Gao-Wang102}
(u,\nabla d)\in L^2(0,T; \dot{B}^0_{\infty,\infty}(\mathbb{R}^3)) \ \ \ \text{or}\ \ \ (\omega,\Delta d)\in L^1(0,T; \dot{B}^0_{\infty,\infty}(\mathbb{R}^3)),
\end{equation}
then the solution $(u,d)$ can also be extended beyond $T$.  In two-dimensional case, Qiu and Wang \cite{QW23} proved that if
\begin{equation}\label{serrin23}
u\in L^2(0,T;L^\infty(\mathbb{R}^2)) \ \ \ \text{and}\ \ \ \nabla d\in L^8(0,T;L^4(\mathbb{R}^2)),
\end{equation}
then the solution $(u,d)$ can be extended beyond $T$. Qiu and Wang \cite{QW25} further proved that the assumption $u\in L^2(0,T;L^\infty(\mathbb{R}^2))$ in \eqref{serrin23} is redundant, and established Serrin-type criteria depending only on $\nabla d$ as
\begin{equation}\label{Qiu-Wang251}
\nabla d \in L^k(0,T;L^l(\mathbb{R}^2))  \ \ \ \text{with }\ \ \ \frac{2}{k} + \frac{2}{l} \leq 1 \ \ \ \text{and}\ \ \ 2<l\leq\infty
\end{equation}
or
\begin{equation}\label{Qiu-Wang252}
\nabla^2 d\in L^k(0,T; \dot{B}^{-l}_{\infty,\infty}(\mathbb{R}^2)) \ \ \ \text{with }\ \ \ \frac{1}{k} + \frac{l}{2} \leq 1 \ \ \ \text{and}\ \ \ 0<l<2.
\end{equation}
In three-dimensional case, Qiu, Deng and Wang \cite{QDW25} established several Serrin type blow-up criteria to the system \eqref{NSLL}--\eqref{far field behaviors} and proved that if $T_*$ is the maximal existence time and $ 0 < T_* < \infty $, then
\begin{equation}\label{Qiu-Deng-Wang251}
\lim_{T \to T_*} \left( \| u \|_{L^{k_1}(0,T; L^{\ell_1})} + \| \nabla d \|_{L^{k_2}(0,T; L^{\ell_2})} \right) = \infty, \ \ \ \frac{2}{k_i} + \frac{3}{\ell_i} \leq 1,\ \  i=1,2,
\end{equation}
and
\begin{equation}\label{Qiu-Deng-Wang252}
\lim_{T \to T_*} \big( \| \nabla u \|_{L^{k_1}\left(0,T; \dot{B}^{-\ell_1}_{\infty,\infty}\right)} + \| \nabla^2 d \|_{L^{k_2}\left(0,T; \dot{B}^{-\ell_2}_{\infty,\infty}\right)} \big) = \infty, \ \ \  \frac{1}{k_i} + \frac{\ell_i}{2} \leq 1, \ \ i=1,2.
\end{equation}
Recently, in \cite{LZ26}, the present authors established a new blow-up criterion of local strong solutions in terms of the horizontal gradient of two horizontal velocity components and the gradient of magnetization field. More precisely, it was shown that,  if $T_* < +\infty$, then
\begin{align}\label{Lu-Zhao26}
\lim_{T \to T_*}  \big( \| \nabla_h u^h \|_{L^{q}(0,T;\dot{B}^0_{p,\frac{2p}{3}})} + \| \nabla d \|_{L^{2}(0,T;\dot{B}^0_{\infty,\infty})} \big)  = \infty \quad \text{with} \quad \frac{3}{p} + \frac{2}{q} = 2, \quad \frac{3}{2} < p \leq \infty,
\end{align}
where $ \nabla_h = (\partial_1, \partial_2,0) $ and $ u^h = (u^1, u^2,0)$ denote the horizontal gradient and the horizontal velocity components, respectively. For further results on the  global existence, uniqueness and regularity of weak solutions, as well as the global existence and decay rates of smooth solutions with small initial data in various functional spaces of the (nonhomogeneous) NSLL system \eqref{NSLL}--\eqref{far field behaviors} with or without DM interaction and $V$-flow terms, we refer the reader to see \cite{DZ20, FGG10, QW24, WG17, WYZ25, WLY18, ZLY16} and references therein.
\smallbreak

Motivated by the preceding results, our aim is to extend the logarithmically improved blow-up criteria \eqref{WMW22 1} and \eqref{WMW22 2}, originally obtained for the nematic liquid-crystal system, to the Navier-Stokes-Landau-Lifshitz system  \eqref{NSLL}--\eqref{far field behaviors} with DM interaction and $V$-flow. Before stating our main results, we recall the following local well-posedness result established in  \cite{HWYQ24}.

\begin{theorem}\label{local existence}
For any $s\ge 2$,  assume that $V\in  H^{s+2}(\mathbb{R}^3)$ is time-independent, $f\in L^2(0,\infty; H^{s-1}(\mathbb{R}^3))$,  $ u_0 \in H^s(\mathbb{R}^3, \mathbb{R}^3) $ with $ \nabla \cdot u_0 = 0 $, $ d_0 \in H^{s+1}_{\overline{d}}(\mathbb{R}^3, \mathbb{S}^2) $. Then there exists a positive time $T$ depending only on $\| (u_0, \nabla d_0) \|_{H^s} $ such that the system \eqref{NSLL}--\eqref{far field behaviors} admits a unique local solution $(u, d)$ satisfying
\begin{equation}
\begin{cases}\label{de1.1}
u \in C([0, T], H^s(\mathbb{R}^3, \mathbb{R}^3)) \cap C^1([0, T], H^{s-2}(\mathbb{R}^3, \mathbb{R}^3)), \\
d \in C([0, T], H^{s+1}_{\overline{d}}(\mathbb{R}^3, \mathbb{S}^2)) \cap C^1([0, T], H^{s-1}_{\overline{d}}(\mathbb{R}^3, \mathbb{S}^2)).
\end{cases}
\end{equation}
where $H^s_{\overline{d}}(\mathbb{R}^3, \mathbb{S}^2) := \left\{ d : d - \overline{d} \in H^s(\mathbb{R}^3, \mathbb{R}^3), |d| = 1\ \text{ a.e. in }\ \mathbb{R}^3 \right\}.$
\end{theorem}

Now we state the main results of this paper.
\begin{theorem}\label{th1.2}
Let $ u_0 \in H^3(\mathbb{R}^3, \mathbb{R}^3) $ with $\nabla \cdot u_0 = 0$, $V=V(x)\in H^5(\mathbb{R}^3)$ be time-independent and $ d_0 \in H^4_{\overline{d}}( \mathbb{R}^3, \mathbb{S}^2 ) $, and let $ T_{*} > 0 $ be the maximal existence time such that the system \eqref{NSLL}--\eqref{far field behaviors} has a unique solution $(u, d)$ satisfying \eqref{de1.1} for any $ 0 < T < T_{*} $. If $ T_{*} < +\infty $, then
\begin{equation}\label{first logarithmically improved blow-up criteria for NSLL}
\int_{0}^{T_{*}} \frac{\|\nabla_h u^h\|_{\dot{B}^{0}_{\infty,\infty}} + \|\nabla d\|^{2}_{\dot{B}^{0}_{\infty,\infty}}}{\sqrt{1 + \log(1 + \|\nabla u\|_{\dot{B}^{0}_{\infty,\infty}} + \|\nabla d\|_{\dot{B}^{0}_{\infty,\infty}})}} dt = \infty,
\end{equation}
where $ u^h = (u^1, u^2, 0)$ , $\nabla_h = (\partial_1, \partial_2, 0) $. Equivalently, for some $T>0$,  if
\begin{equation*}
\int_{0}^{T} \frac{\|\nabla_h u^h\|_{\dot{B}^{0}_{\infty,\infty}} + \|\nabla d\|^{2}_{\dot{B}^{0}_{\infty,\infty}}}{\sqrt{1 + \log(1 + \|\nabla u\|_{\dot{B}^{0}_{\infty,\infty}} + \|\nabla d\|_{\dot{B}^{0}_{\infty,\infty}})}} dt<\infty,
\end{equation*}
then $(u,d)$ can be smoothly extended beyond $T$.
\end{theorem}
\noindent\textbf{Remark 1.1.}
In view of  the Sobolev embeddings $L^{\infty}(\mathbb{R}^3) \subset BMO(\mathbb{R}^3) \subset \dot{B}^{0}_{\infty,\infty}(\mathbb{R}^3)$, Theorem \ref{th1.2} remains true if we replace the condition \eqref{first logarithmically improved blow-up criteria for NSLL} by
\begin{align*}
\int_{0}^{T_{*}} \frac{\|\nabla_h u^h\|_{BMO} + \|\nabla d\|^{2}_{BMO}}{\sqrt{1 + \log(1 + \|\nabla u\|_{BMO} + \|\nabla d\|_{BMO})}} dt = \infty
\end{align*}
or
\begin{align*}
\int_{0}^{T_{*}} \frac{\|\nabla_h u^h\|_{L^\infty} + \|\nabla d\|^{2}_{L^\infty}}{\sqrt{1 + \log(1 + \|\nabla u\|_{L^\infty} + \|\nabla d\|_{L^\infty})}} dt = \infty.
\end{align*}

\begin{theorem}\label{th1.4}
Let $ u_0 \in H^3(\mathbb{R}^3, \mathbb{R}^3) $ with $\nabla \cdot u_0 = 0$, $V=V(x)\in H^5(\mathbb{R}^3)$ be time-independent and $ d_0 \in H^4_{\overline{d}}( \mathbb{R}^3, \mathbb{S}^2 ) $, and let $ T_{*} > 0 $ be the maximal existence time such that the system \eqref{NSLL}--\eqref{far field behaviors} has a unique solution $(u, d)$ satisfying \eqref{de1.1} for any $ 0 < T < T_{*} $. If $ T_{*} < +\infty $, then
\begin{equation}\label{second logarithmically improved blow-up criteria for NSLL}
\int_{0}^{T_{*}} \frac{\|\nabla_h u^h\|_{\dot{B}^{-r}_{\infty,\infty}}^{\frac{4}{3-2r}} + \|\nabla d\|^{2}_{\dot{B}^{0}_{\infty,\infty}}}{\sqrt{1 + \log(1 + \|\nabla u\|_{\dot{B}^{0}_{\infty,\infty}} + \|\nabla d\|_{\dot{B}^{0}_{\infty,\infty}})}} dt = \infty, \quad 0 \leq r \leq 1.
\end{equation}
Equivalently, for some $T>0$ and $0 \leq r \leq 1$,  if
\begin{equation*}
\int_{0}^{T} \frac{\|\nabla_h u^h\|_{\dot{B}^{-r}_{\infty,\infty}}^{\frac{4}{3-2r}} + \|\nabla d\|^{2}_{\dot{B}^{0}_{\infty,\infty}}}{\sqrt{1 + \log(1 + \|\nabla u\|_{\dot{B}^{0}_{\infty,\infty}} + \|\nabla d\|_{\dot{B}^{0}_{\infty,\infty}})}} dt <\infty,
\end{equation*}
then $(u,d)$ can be smoothly extended beyond $T$.
\end{theorem}

\noindent\textbf{Remark 1.2.}  Theorem \ref{th1.4} allows the horizontal velocity term to be measured in the negative-order Besov space $\dot B^{-r}_{\infty,\infty}(\mathbb{R}^3)$ $(0\le r\le1)$, and hence provides a family of criteria extending the functional framework of Theorem \ref{th1.2}. At the endpoint $r=0$, however, $\dot{B}^{-r}_{\infty,\infty}(\mathbb{R}^3)$ reduces to $\dot{B}^{0}_{\infty,\infty}(\mathbb{R}^3)$, while the exponent of $\|\nabla_hu^h\|$ in \eqref{second logarithmically improved blow-up criteria for NSLL} becomes $\frac{4}{3}$. In this sense, criterion \eqref{first logarithmically improved blow-up criteria for NSLL} is sharper than \eqref{second logarithmically improved blow-up criteria for NSLL} at $r=0$.
\smallbreak

The remainder of this paper is organized as follows. In Section 2, we shall recall the homogeneous Besov spaces and shall review some important inequalities. In Section 3, we shall present the proof of Theorem \ref{th1.2}; while in Section 4, we shall sketch the proof of Theorem \ref{th1.4}. Throughout the paper,  we shall use $C$ to denote a positive constant whose value may change from line to line.

\section{Preliminaries}
In this section, we shall recall the definition of the homogeneous Besov spaces and list some important analytic tools in the proof of our main results. Let us start with the Littlewood-Paley dyadic decomposition in $\mathbb{R}^3$. We follow \cite{BCD11,T83}. Let $\mathcal{S}(\mathbb{R}^{3})$ be the Schwartz class of rapidly
decreasing functions, and $\mathcal{S}'(\mathbb{R}^{3})$ the space of tempered  distributions. Given $f\in\mathcal{S}(\mathbb{R}^{3})$, its Fourier transform $\mathcal{F}(f)=\widehat{f}$ and its inverse Fourier transform $\mathcal{F}^{-1}(f)=\check{f}$ are, respectively,
defined by
\begin{align*}
\hat{f}(\xi) :=\frac{1}{(2\pi)^{\frac{3}{2}}} \int_{\mathbb{R}^3} f(x) e^{-i x \cdot \xi} dx\ \ \ \text{and}\ \ \  \check{f}(x) :=\frac{1}{(2\pi)^{\frac{3}{2}}} \int_{\mathbb{R}^3} f(\xi) e^{-i x \cdot \xi} d\xi.
\end{align*}
More generally, the Fourier transform of any given $f\in \mathcal{S}'(\mathbb{R}^{3})$ is given by
\begin{align*}
\langle \hat{f}, g \rangle = \langle f, \hat{g} \rangle, \ \ \forall g\in \mathcal{S}(\mathbb{R}^3).
\end{align*}
\smallbreak

Let
\begin{align*}
\mathcal{S}_{h}(\mathbb{R}^{3}):= \left\{\phi \in \mathcal{S}(\mathbb{R}^{3}),\ \
\int_{\mathbb{R}^{3}}\phi(x)x^{\gamma}\text{d}x=0,\ \
|\gamma|=0,1,2,\cdots \right\}.
\end{align*}
Then its dual is given by
\begin{align*}
\mathcal{S}'_{h}(\mathbb{R}^{3})=\mathcal{S}'(\mathbb{R}^{3})/\mathcal{P}(\mathbb{R}^{3}),
\end{align*}
where $\mathcal{P}(\mathbb{R}^{3})$ is the space of polynomial.  Let us choose two
nonnegative radial functions $\chi, \varphi \in
\mathcal{S}(\mathbb{R}^{3})$ supported in $\mathfrak{B}=\{\xi\in
\mathbb{R}^{3}:|\xi|\leq \frac{4}{3}\}$ and
$\mathfrak{C}=\{\xi\in\mathbb{R}^{3}:\frac{3}{4}\leq |\xi|\leq
\frac{8}{3}\}$, respectively, such that
\begin{align*}
\sum_{j\in\mathbb{Z}}\varphi(2^{-j}\xi)=1 \quad\text{ for any
}\xi\in\mathbb{R}^{3}\backslash\{0\}
\end{align*}
and
\begin{align*}
\chi(\xi)+\sum_{j\geq 0}\varphi(2^{-j}\xi)=1\quad\text{ for any }
\xi\in\mathbb{R}^{3}.
\end{align*}
For $j\in \mathbb{Z}$, the homogeneous Littlewood-Paley projection
operators $\Delta_{j}$ and $S_{j}$ are, respectively,
defined by
\begin{align*}
&\Delta_{j} f=2^{3j}\int_{\mathbb{R}^{3}}h(2^{-j}y)f(x-y)\text{d}y \ \ \text{with} \ \ h=\mathcal{F}^{-1}\varphi,\\
&S_{j}f=2^{3j}\int_{\mathbb{R}^{3}}\widetilde{h}(2^{j}y)f(x-y)\text{d}y\ \
\text{with}\ \  \widetilde{h}=\mathcal{F}^{-1}\chi.
\end{align*}
Formally, one has the unit decomposition for any tempered distribution $f\in\mathcal{S}'_{h}(\mathbb{R}^{3})$:
\begin{align*}
f=\sum_{j\in\mathbb{Z}}\Delta_{j}f.
\end{align*}
\smallbreak

Based on the above dyadic blocks, let us recall the definitions of the homogeneous Besov spaces.
\begin{definition}\label{homogeneous Besov space}
Let $s \in \mathbb{R}, p, r \in [1, \infty]$. The homogeneous Besov space $\dot {B}_{p,r}^s(\mathbb{R}^3)$ is defined by
\begin{align*}
\dot {B}_{p,r}^s(\mathbb{R}^3) := \left\{ f \in \mathcal{S}'_h(\mathbb{R}^3): \|f\|_{\dot {B}_{p,r}^s} < \infty \right\},
\end{align*}
where
\begin{align*}
\|f\|_{\dot {B}_{p,r}^s}:=
\begin{cases}
\left( \sum_{j\in \mathbb{Z}} 2^{jsr} \|\Delta_j f\|_{L^p}^{r} \right)^{\frac{1}{r}}\ \  & \text{for }\ \ 1 \leq r < \infty, \\
\sup_{j\in \mathbb{Z}} 2^{js} \|\Delta_j f\|_{L^p}\ \  & \text{for }\ \  r = \infty.
\end{cases}
\end{align*}
\end{definition}

Now let us recall some important lemmas that will be used in the proof of our results. The first one is the following well-known Gagliardo-Nirenberg inequality.
\begin{lemma}\label{GN-eq}
Let $\Omega$ be either $\mathbb{R}^3$ or a bounded Lipschitz domain in $\mathbb{R}^3$, and let $u$ be any function in $W^{m,r}(\Omega) \cap W^{k,q}(\Omega)$ with $1 \leq r, q \leq +\infty$. For any integer $j$ satisfying $0 \leq k \leq j < m$, and for any $\theta$ in the interval $0 < \theta \leq 1$, define $p$ by the relation
\begin{align*}
\frac{1}{p} - \frac{j}{3} = \theta\left( \frac{1}{r} - \frac{m}{3} \right) + (1 - \theta)\left( \frac{1}{q} - \frac{k}{3} \right).
\end{align*}
Then there exists a positive constant $C$ such that
\begin{equation}\label{Gagliardo-Nirenberg inequality}
\| \nabla^{j} u \|_{L^{p}(\Omega)} \leq C \, \| \nabla^m u \|_{L^{r}(\Omega)}^{\theta} \, \|\nabla^k u \|_{L^{q}(\Omega)}^{1 - \theta}.
\end{equation}
\end{lemma}

The following lemma is a refinement of the Sobolev interpolation inequality, see Theorem 2.42 in \cite{BCD11} for a proof.
\begin{lemma}\label{refined Sobolev interpolation}
Let $\alpha>0$ and  $1\leq q<p<\infty$. Then there
exists a positive constant $C$ depending only on $\alpha$, $\beta$, $p$ and $q$
such that
\begin{equation}\label{interpolation inequality of Besov 1}
\|f\|_{L^{p}}\leq C\|f\|_{\dot{B}^{-\alpha}_{\infty,\infty}}^{1-\theta}\|f\|_{\dot{B}^{\beta}_{q,q}}^{\theta} \ \ \ \text{with}\ \ \ \beta=\alpha(\frac{p}{q}-1)\ \ \ \text{and}\ \ \  \theta=\frac{q}{p}
\end{equation}
holds for all $f\in
\dot{B}^{-\alpha}_{\infty,\infty}(\mathbb{R}^{3})\cap\dot{B}^{\beta}_{q,q}(\mathbb{R}^{3})$.
\end{lemma}
\vskip.1in

It is of interest to notice that, for any $s\in\mathbb{R}$,
the homogeneous Sobolev space $\dot H^s(\mathbb{R}^3)$ can be identified with the homogeneous Besov space $ \dot{B}_{2,2}^s(\mathbb{R}^3) $, which is endowed with the equivalent norm $\|f\|_{\dot H^s} = \|(-\Delta)^{\frac{s}{2}} f\|_{L^2}$. Thus, from Lemma \ref{refined Sobolev interpolation} above, we have the following interpolation inequality:
\begin{equation}\label{interpolation inequality of Besov 2}
\|f\|_{L^{p}}\leq C\|f\|_{\dot{B}^{-\alpha}_{\infty,\infty}}^{1-\frac{2}{p}}\|f\|_{\dot{H}^{\alpha(\frac{p}{2}-1)}}^{\frac{2}{p}}.
\end{equation}
\vskip.1in

We also need to use the following well-known product and commutator estimates (cf. \cite{BCD11, KP88, KPV91}).
\begin{lemma}\label{commutator estimates}
Let $s>0$ and $1<p, q_1, p_2<\infty$  such that $\frac{1}{p}=\frac{1}{p_{1}}+\frac{1}{q_{1}}=\frac{1}{p_{2}}+\frac{1}{q_{2}}$. Then we have
\begin{align}\label{product estimate}
&\|\Lambda^s(fg)\|_{L^p} \leq C\left(\|f\|_{L^{p_1}}\|\Lambda^s g\|_{L^{q_1}} + \|\Lambda^s f\|_{L^{p_2}}\|g\|_{L^{q_2}}\right),
\\
\label{commutator estimate}
&\|\Lambda^{s}(fg)-f\Lambda^s g\|_{L^{p}}\leq
C\big(\|\Lambda f\|_{L^{p_{1}}}\|\Lambda^{s-1}g\|_{L^{q_{1}}}+\|\Lambda^{s}f\|_{L^{p_{2}}}\|g\|_{L^{q_{2}}}\big),
\end{align}
where $\Lambda:=\sqrt{-\Delta}$.
\end{lemma}

To prove Theorem \ref{th1.2}, the crucial step is to establish the higher-order derivative estimates of solutions by using the following Logarithmic Sobolev inequality, which the proof can be found in \cite{BGRT21}, and it is a slight modification of the one in \cite{KOT02}.
\begin{lemma}\label{logarithmic Sobolev inequality}
Let $s>\frac{3}{2}$, suppose that $\nabla f\in \dot{B}^{-1}_{\infty,\infty}(\mathbb{R}^{3})$ and $f\in H^{s}(\mathbb{R}^{3})$. Then there exists $C>0$ such that
\begin{equation}\label{logarithmic Sobolev inequality}
\|f\|_{L^{\infty}}\leq
C\left(1+\|\nabla f\|_{\dot{B}^{-1}_{\infty,\infty}}\sqrt{\log^{+}\|f\|_{H^{s}}}\right),
\end{equation}
where $H^{s}(\mathbb{R}^{3})$ denotes the standard Sobolev space and
\begin{equation*}
\log^{+}x=
\begin{cases}
\log x, \ \  &x>e,\\
1,\ \ \ &0\leq x\leq e.
\end{cases}
\end{equation*}
\end{lemma}

Finally, let us prove the following Sobolev embedding results.
\begin{lemma}\label{Sobolev embedding}
For any $u\in H^{4}(\mathbb{R}^3)$,  we have
\begin{equation}\label{Sobolev embedding of u}
\|\nabla u\|_{\dot{B}^{0}_{\infty,\infty}}\leq
C(\|u\|_{L^{2}}+\|\nabla\Delta u\|_{L^{2}}),
\end{equation}
\begin{equation}\label{Sobolev embedding of d}
\|\nabla u\|_{\dot{B}^{0}_{\infty,\infty}}\leq
C(\|\nabla u\|_{L^{2}}+\|\Delta^{2} u\|_{L^{2}}).
\end{equation}
\end{lemma}
\begin{proof}
By using the Sobolev embedding $L^{\infty}(\mathbb{R}^3)\hookrightarrow \dot{B}^{0}_{\infty,\infty}(\mathbb{R}^3)$ and the Gagliardo-Nirenberg inequality \eqref{Gagliardo-Nirenberg inequality}, we obtain
\begin{align*}
&\|\nabla u\|_{\dot{B}^{0}_{\infty,\infty}}\leq C\|\nabla u\|_{L^{\infty}}\leq  C\|u\|_{L^2}^\frac{1}{6}\|\nabla\Delta u\|_{L^2}^\frac{5}{6}\leq C (\|u\|_{L^2}+\|\nabla\Delta u\|_{L^2}),\\
&\|\nabla u\|_{\dot{B}^{0}_{\infty,\infty}}\leq C\|\nabla u\|_{L^{\infty}}\leq  C\|\nabla u\|_{L^2}^\frac{1}{2}\|\Delta^2 u\|_{L^2}^\frac{1}{2}\leq C (\|\nabla u\|_{L^2}+\|\Delta^2 u\|_{L^2}).
\end{align*}
We complete the proof of Lemma \ref{Sobolev embedding}.
\end{proof}

\section{Proof of Theorem \ref{th1.2}}
In this section, we present the proof of Theorem \ref{th1.2}.  Suppose that \eqref{first logarithmically improved blow-up criteria for NSLL} is not true. Then there exists a positive constant $M_0$ such that
\begin{equation}\label{contradiction condition}
\int_{0}^{T_{*}} \frac{\|\nabla_h u^h\|_{\dot{B}^{0}_{\infty,\infty}} + \|\nabla d\|^{2}_{\dot{B}^{0}_{\infty,\infty}}}{\sqrt{1 + \log(1 + \|\nabla u\|_{\dot{B}^{0}_{\infty,\infty}} + \|\nabla d\|_{\dot{B}^{0}_{\infty,\infty}})}} dt \leq M_0.
\end{equation}
In the sequel, we shall show that if \eqref{contradiction condition} holds, then there exists a positive constant $C$ depending only on $u_0$, $d_0$, $T_*$ and $M_0$ such that
\begin{equation}\label{bound of nable delta u and delta^2 d}
\limsup_{t \to T_*^-}(\|\nabla \Delta u\|^2_{L^2} + \|\Delta^2 d\|^2_{L^2}) \leq C.
\end{equation}
Estimate \eqref{bound of nable delta u and delta^2 d} guarantees that the local strong solution $(u, d)$ remains uniformly bounded in the required higher-order Sobolev norms as $t\to T_*^-$. The local existence theory therefore allows the solution to be continued beyond $T_*$, contradicting the maximality of $T_*$.
\smallbreak

The proof is divided into the following three steps.
\smallbreak

\textit{Step 1. The $ L^2 $ estimates of $ u $ and $ \nabla d $.} The fundamental $L^2$ estimates of $u$ and $\nabla d$ have already been established in \cite{LZ26}, thus we have for all  $0<T\leq T_*$,
\begin{align}\label{estimate of u and nabla d}
\sup_{0\leq t\leq T}& \left( \|u(\cdot, t)\|_{L^2}^2 + \|\nabla d(\cdot, t)\|_{L^2}^2 \right) +2\int_{0}^{T}\big(\|\nabla
u(s)\|_{L^{2}}^{2}+\|\Delta d(s)\|_{L^{2}}^{2}\big)ds\nonumber\\
&\leq \{\|u_0\|_{L^2}^2 +\|\nabla d_0\|_{L^2}^2  \}\times\exp\Big\{C\int_0^T \left(\|V\|_{L^\infty} +1\right)ds\Big\}\leq C.
\end{align}

\textit{Step 2. The $ L^2 $ estimates of  $\nabla u $ and $\Delta d $.}
Multiplying the first equations of \eqref{NSLL1} by $-\Delta u$,  integrating with respect to
$x$ over $\mathbb{R}^{3}$, and using integration
by parts, one has
\begin{align}\label{l2 bound of nabla u}
\frac{1}{2}\frac{d}{dt}\|\nabla u(t)\|_{L^{2}}^{2}+\|\Delta
u(t)\|_{L^{2}}^{2}=\int_{\mathbb{R}^3} (u \cdot \nabla) u \cdot \Delta u dx + \int_{\mathbb{R}^3} \nabla \cdot (\nabla d \odot \nabla d) \cdot \Delta u dx.
\end{align}
Similarly, applying $\Delta$ on the third equations of \eqref{NSLL1}, multiplying the resulting equations by $\Delta d$,  integrating with respect to $x$ over $ \mathbb{R}^3$, and using integration
by parts,  one has
\begin{align}\label{l2 bound of delta d}
\frac{1}{2} \frac{d}{dt} \|\Delta d\|_{L^2}^2& + \|\nabla \Delta d\|_{L^2}^2=- \int_{\mathbb{R}^3} \Delta (u \cdot \nabla d) \cdot \Delta d \, dx + \int_{\mathbb{R}^3} \Delta (|\nabla d|^2 d) \cdot \Delta d dx \nonumber\\
&-\int_{\mathbb{R}^3}\Delta (d\times\Delta d)\cdot\Delta d dx - \int_{\mathbb{R}^3}\Delta (d\times(V\cdot\nabla d+\nabla\times d))\cdot\Delta d dx\nonumber\\
&-\int_{\mathbb{R}^3}\Delta (d\times (d\times(V\cdot\nabla d+\nabla\times d)))\cdot\Delta d dx.
\end{align}
Combining \eqref{l2 bound of nabla u} and \eqref{l2 bound of delta d} together,  we get
\begin{align}\label{l2 bound of nabla u and delta d}
\frac{1}{2}& \frac{d}{dt} (\|\nabla u\|_{L^2}^2 \!+\! \|\Delta d\|_{L^2}^2) \!+\! \|\Delta u\|_{L^2}^2 \!+\! \|\nabla \Delta d\|_{L^2}^2=\! \int_{\mathbb{R}^3}\! (u \cdot \nabla) u \cdot \Delta u dx \!+\! \int_{\mathbb{R}^3} \nabla \cdot (\nabla d \odot \nabla d) \cdot \Delta u dx \nonumber\\
&- \int_{\mathbb{R}^3} \Delta (u \cdot \nabla d) \cdot \Delta d dx + \int_{\mathbb{R}^3} \Delta (|\nabla d|^2 d) \cdot \Delta ddx-\int_{\mathbb{R}^3}\Delta (d\times\Delta d)\cdot\Delta d dx\nonumber\\
& - \int_{\mathbb{R}^3}\Delta (d\times(V\cdot\nabla d+\nabla\times d))\cdot\Delta d dx-\int_{\mathbb{R}^3}\Delta (d\times (d\times(V\cdot\nabla d+\nabla\times d)))\cdot\Delta d dx\nonumber\\
&:=I_1+I_2+I_3+I_4+I_5+I_6+I_7.
\end{align}
For the first term $I_1$, notice that
\begin{align*}
I_1 & = \int_{\mathbb{R}^3} \sum_{i,j,k=1}^{3} u_i \partial_i u_j \partial_k^2 u_j dx= - \int_{\mathbb{R}^3} \Big( \sum_{i,j,k=1}^{3} \partial_k u_i \partial_i u_j \partial_k u_j + \sum_{i,j,k=1}^{3} \frac{1}{2} u_i \partial_i (\partial_k u_j)^2 \Big) dx \nonumber\\
&= - \int_{\mathbb{R}^3} \Big( \sum_{i,k=1}^{2} \sum_{j=1}^{3} \partial_k u_i \partial_i u_j \partial_k u_j + \sum_{i,j=1}^{2} \partial_3 u_i \partial_i u_j \partial_3 u_j + \sum_{i=1}^{2} \partial_3 u_i \partial_i u_3 \partial_3 u_3\nonumber\\
&\quad+ \sum_{j,k=1}^{2} \partial_k u_3 \partial_3 u_j \partial_k u_j + \sum_{k=1}^{2} \partial_k u_3 \partial_3 u_3 \partial_k u_3 + \sum_{j=1}^{3} \partial_3 u_3 \partial_3 u_j \partial_3 u_j \Big) dx,
\end{align*}
thus using the fact $\nabla \cdot u = 0$,  we can bound it as
\begin{align*}
I_1 \leq C \int_{\mathbb{R}^3} |\nabla_h u^h| |\nabla u|^2 dx.
\end{align*}
By further applying the H\"{o}lder's inequality,  the logarithmic Sobolev inequality \eqref{logarithmic Sobolev inequality} and Lemma \ref{Sobolev embedding}, we see that
\begin{align}\label{estimate of I_1}
I_1 &\leq C \|\nabla_h u^h\|_{L^\infty} \|\nabla u\|_{L^2}^2 \nonumber\\
&\leq C \left(1 + \|\nabla \nabla_h u^h\|_{\dot{B}^{-1}_{\infty,\infty}} \log^{\frac{1}{2}}(1 + \|\nabla \Delta u\|_{L^2})\right) \|\nabla u\|_{L^2}^2 \nonumber\\
&\leq C \left(1 + \|\nabla_h u^h\|_{\dot{B}^{0}_{\infty,\infty}} \log^{\frac{1}{2}}(1 + \|\nabla \Delta u\|_{L^2})\right) \|\nabla u\|_{L^2}^2 \nonumber\\
&\leq C \Big(1+\frac{\|\nabla_h u^h\|_{\dot{B}^{0}_{\infty,\infty}}}{\sqrt{1+\log(1+\|\nabla u\|_{\dot{B}^{0}_{\infty,\infty}} + \|\nabla d\|_{\dot{B}^{0}_{\infty,\infty}})}} \sqrt{1+\log(1+\|\nabla u\|_{\dot{B}^{0}_{\infty,\infty}} + \|\nabla d\|_{\dot{B}^{0}_{\infty,\infty}})}\nonumber\\
&\quad \times \log^{\frac{1}{2}}(1+\|\nabla\Delta u\|_{L^2})\Big)\Big(\|\nabla u\|_{L^2}^2 +1\Big) \nonumber\\
&\leq C \Big(1\!+\!\frac{\|\nabla_h u^h\|_{\dot{B}^{0}_{\infty,\infty}}}{\sqrt{1+\log(1+\|\nabla u\|_{\dot{B}^{0}_{\infty,\infty}} + \|\nabla d\|_{\dot{B}^{0}_{\infty,\infty}})}}\Big)\log\big(1\!+\!\|\nabla\Delta u\|_{L^2}^2\!+\!\|\Delta^2 d\|_{L^2}^2\big)\big(\|\nabla u\|_{L^2}^2\!+\!1\big).
\end{align}
For the terms $I_2$ and $I_3$, notice some cancellations that
\begin{align*}
I_2 \!+\!I_3 &= \!\int_{\mathbb{R}^3} \sum_{i,j,k=1}^{3}\big[(\partial_i \partial_j d_k \partial_j d_k  \!+\!  \partial_i d_k \partial_j^2 d_k)\Delta u_i  \!-\!  (\Delta u_i \partial_i d_k \Delta d_k  \!+\!  2\nabla u_i \partial_i \nabla d_k \Delta d_k  \!+\!  u_i \partial_i \Delta d_k \Delta d_k)\big] dx \nonumber\\
&= -2\int_{\mathbb{R}^3} \sum_{i,j,k=1}^{3} \nabla u_i \partial_i \nabla d_k \Delta d_k dx \nonumber\\
&\leq C \int_{\mathbb{R}^3} |\nabla u| |\nabla^2 d| |\Delta d| dx,
\end{align*}
thus we can use the interpolation inequality \eqref{interpolation inequality of Besov 2} with the fact that, the norms $\|\Delta d\|_{\dot{B}^{-1}_{\infty,\infty}}$ and  $\|\nabla d\|_{\dot{B}^{0}_{\infty,\infty}}$ are equivalent, to deduce that
\begin{align}\label{estimate of I_2 + I_3}
I_2 + I_3 &\leq C \|\nabla u\|_{L^2} \|\Delta d\|_{L^4}^2 \leq C \|\nabla u\|_{L^2} \|\nabla d\|_{\dot{B}^{0}_{\infty,\infty}} \|\nabla \Delta d\|_{L^2} \nonumber\\
&\leq\frac{1}{10} \|\nabla \Delta d\|_{L^2}^2+ C \|\nabla d\|_{\dot{B}^{0}_{\infty,\infty}}^2 \|\nabla u\|_{L^2}^2  \nonumber\\
&\leq \frac{1}{10} \|\nabla \Delta d\|_{L^2}^2+ C \frac{\|\nabla d\|_{\dot{B}^{0}_{\infty,\infty}}^2}{\sqrt{1+\log(1+\|\nabla u\|_{\dot{B}^{0}_{\infty,\infty}} + \|\nabla d\|_{\dot{B}^{0}_{\infty,\infty}})}} \nonumber\\
&\quad\times\log(1+\|\nabla \Delta u\|_{L^2}^2+\|\Delta^2 d\|_{L^2}^2) \|\nabla u\|_{L^2}^2.
\end{align}
For $I_4$ and $I_5$,  applying the H\"{o}lder's inequality, the Young's inequality, the product estimate \eqref{product estimate}, the interpolation inequality \eqref{interpolation inequality of Besov 2} and the fact $|d| = 1$, we obtain
\begin{align}\label{estimate of I_4}
I_4 &\leq \| \Delta(|\nabla d|^2 d) \|_{L^{\frac{4}{3}}} \| \Delta d \|_{L^4} \nonumber\\
&\leq C\Big( \| d \|_{L^\infty}\|\Delta d\|_{L^{\frac{8}{3}}}^2+\| d \|_{L^\infty}\|\nabla d\|_{L^4}\|\nabla\Delta d\|_{L^2}+\|\nabla d\|_{L^4}^2\|\Delta d\|_{L^4} \Big)\|\Delta d\|_{L^4} \nonumber\\
&\leq  C\left( \| d \|_{L^\infty}\| \nabla d \|_{L^4}  \| \nabla \Delta d \|_{L^2} + \| \nabla d \|_{L^4}^2\| \Delta d \|_{L^4}  \right) \| \Delta d \|_{L^4} \nonumber\\
&\leq \frac{1}{20} \| \nabla \Delta d \|_{L^2}^2+C\| \nabla d \|_{L^4}^2   \| \Delta d \|_{L^4}^2 \nonumber\\
&\leq  \frac{1}{20} \| \nabla \Delta d \|_{L^2}^2+C  \| d \|_{L^\infty}\| \nabla d \|_{\dot{B}^{0}_{\infty, \infty}} \| \nabla \Delta d \|_{L^2} \| \Delta d \|_{L^2}  \nonumber\\
&\leq \frac{1}{10} \| \nabla \Delta d \|_{L^2}^2+ C \| \nabla d \|_{\dot{B}^{0}_{\infty, \infty}}^2 \| \Delta d \|_{L^2}^2  \nonumber\\
&\leq \frac{1}{10} \| \nabla \Delta d \|_{L^2}^2+ C \frac{\| \nabla d \|_{\dot{B}^{0}_{\infty, \infty}}^2}{\sqrt{1 + \log(1 + \| \nabla u \|_{\dot{B}^{0}_{\infty, \infty}} + \| \nabla d \|_{\dot{B}^{0}_{\infty, \infty}})}} \nonumber\\
&\quad\times\log(1 + \| \nabla \Delta u \|_{L^2}^2 + \| \Delta^2 d \|_{L^2}^2) \| \Delta d \|_{L^2}^2;
\end{align}
\begin{align}\label{estimate of I_5}
I_5 &=\int_{\mathbb{R}^3} (\nabla d\times\Delta d)\cdot\nabla\Delta d dx\nonumber\\
&\leq \| \nabla d \|_{L^4}\| \Delta d\|_{L^4} \|\nabla \Delta d\|_{L^2} \nonumber\\
&\leq \frac{1}{20} \|\nabla \Delta d\|_{L^2}^2 + C\|\nabla d\|_{L^4}^2 \|\Delta d\|_{L^4}^2\nonumber\\
&\leq \frac{1}{20} \|\nabla \Delta d\|_{L^2}^2 + C\| d\|_{L^\infty}\|\nabla d\|_{\dot{{B}}_{\infty,\infty}^0} \|\Delta d\|_{L^2}\|\nabla\Delta d\|_{L^2} \nonumber\\
&\leq \frac{1}{10} \|\nabla \Delta d\|_{L^2}^2 + C \frac{\| \nabla d \|_{\dot{B}^{0}_{\infty, \infty}}^2}{\sqrt{1 + \log(1 + \| \nabla u \|_{\dot{B}^{0}_{\infty, \infty}} + \| \nabla d \|_{\dot{B}^{0}_{\infty, \infty}})}} \nonumber\\
&\quad\times\log(1 + \| \nabla \Delta u \|_{L^2}^2 + \| \Delta^2 d \|_{L^2}^2)\| \Delta d \|_{L^2}^2,
\end{align}
where we have used the fact $\int_{\mathbb{R}^3} (d\times\nabla \Delta d)\cdot\nabla\Delta d dx=0$ and  the following Gagliardo-Nirenberg inequality
\begin{align*}
\| \nabla d \|_{L^4} \leq C \| d \|_{L^\infty}^{\frac{1}{2}} \| \Delta d \|_{L^2}^{\frac{1}{2}}, \quad
\|\Delta d\|_{L^{\frac{8}{3}}}^2 \leq C\|\nabla d\|_{L^4}\|\nabla\Delta d\|_{L^2}.
\end{align*}
For $I_6$ and $I_7$,  using the H\"{o}lder's inequality,  the inequality \eqref{interpolation inequality of Besov 1} with $f = \nabla d$,  the fact $|d| = 1$, and the basic energy inequality \eqref{estimate of u and nabla d}, we obtain
\begin{align}\label{estimate of I_6}
I_6 &=\int_{\mathbb{R}^3}\nabla (d\times(V\cdot\nabla d+\nabla\times d))\cdot\nabla\Delta d dx\nonumber\\
&=\int_{\mathbb{R}^3}\big(\nabla d \times(V\cdot\nabla d+\nabla\times d)+d\times(\nabla V\cdot\nabla d+V\cdot\nabla^2 d+\nabla\times \nabla d)\big)\cdot\nabla\Delta d dx\nonumber\\
&\leq C(\|(V,\nabla V)\|_{L^\infty} +1) (\|\nabla d\|_{L^4}^2+\|\nabla d\|_{L^2}+\|\nabla^2 d\|_{L^2})\|\nabla \Delta d\|_{L^2}\nonumber\\
&\leq C(\|(V,\nabla V)\|_{L^\infty} +1) (\| d\|_{L^\infty}\|\Delta d\|_{L^2}+\|\Delta d\|_{L^2}+1)\|\nabla \Delta d\|_{L^2}\nonumber\\
&\leq\frac{1}{10} \|\nabla \Delta d\|_{L^2}^2+ C(\|\Delta d\|_{L^2}^2+1);
\end{align}
\begin{align}\label{estimate of I_7}
I_7 &=\int_{\mathbb{R}^3}\nabla (d\times (d\times(V\cdot\nabla d+\nabla\times d)))\cdot\nabla\Delta d dx\nonumber\\
&=\int_{\mathbb{R}^3}\big(\nabla d\times (d\times(V\cdot\nabla d+\nabla\times d))+ d\times \nabla d\times(V\cdot\nabla d+\nabla\times d)\nonumber\\
&\quad+d\times (d\times(\nabla V\cdot\nabla d+V\cdot\nabla^2 d+\nabla\times \nabla d))\big)\cdot\nabla\Delta d dx\nonumber\\
&\leq C(\|(V,\nabla V)\|_{L^\infty} +1) (\| d\|_{L^\infty}\|\Delta d\|_{L^2}+\|\nabla^2 d\|_{L^2}+C)\|\nabla \Delta d\|_{L^2}\nonumber\\
&\leq\frac{1}{10} \|\nabla \Delta d\|_{L^2}^2+ C(\|\Delta d\|_{L^2}^2+1).
\end{align}
Combining \eqref{estimate of I_1} -- \eqref{estimate of I_7} into \eqref{l2 bound of nabla u and delta d}, one has
\begin{align}\label{estimate of nabla nable u and delta d}
&\quad\frac{d}{dt} ( \| \nabla u \|_{L^2}^2 + \| \Delta d \|_{L^2}^2 ) + \| \Delta u \|_{L^2}^2 + \| \nabla \Delta d \|_{L^2}^2 \nonumber\\
&\leq C_* \Big( 1 + \frac{\| \nabla_h u^h \|_{\dot{B}^{0}_{\infty, \infty}} + \| \nabla d \|_{\dot{B}^{0}_{\infty, \infty}}^2}{\sqrt{1 + \log(1 + \| \nabla u \|_{\dot{B}^{0}_{\infty, \infty}} + \| \nabla d \|_{\dot{B}^{0}_{\infty, \infty}})}} \Big) \log(1 + \| \nabla \Delta u \|_{L^2} ^2+ \| \Delta^2 d \|_{L^2}^2) \nonumber\\
&\quad \times ( \| \nabla u \|_{L^2}^2 + \| \Delta d \|_{L^2}^2 +1 ),
\end{align}
here and in what follows, the constant $C_*$ is special; it will enter the exponent of $(1+\mathcal{Y}(t))$ in the Gronwall argument. We distinguish it from the generic constant $C$.

By \eqref{contradiction condition}, we conclude that for any small constant $\varepsilon > 0$, there exists a time $T_\varepsilon \in (0, T_*)$ such that
\begin{equation}\label{small}
\int_{T_\varepsilon}^{T_*} \frac{\| \nabla_h u^h \|_{\dot{B}_{\infty, \infty}^0} + \| \nabla d \|_{\dot{B}_{\infty, \infty}^0}^2}{\sqrt{1 + \log(1 + \| \nabla u \|_{\dot{B}_{\infty, \infty}^0} + \| \nabla d \|_{\dot{B}_{\infty, \infty}^0})}} dt < \varepsilon.
\end{equation}
For any $t$ satisfying $T_\varepsilon \leq t < T_*$, we set
\begin{equation*}
\mathcal{Y}(t) := \sup_{T_\varepsilon \leq s \leq t} (\| \nabla \Delta u(s) \|_{L^2}^2 + \| \Delta^2 d(s) \|_{L^2}^2).
\end{equation*}
Since the function $\mathcal{Y}(t)$ is nondecreasing,  Gronwall's inequality applied to \eqref{estimate of nabla nable u and delta d} on the interval $[T_{\varepsilon}, t]$ yields
\begin{align}\label{l2 bound of nabla u and delta d2}
&\| \nabla u(t) \|_{L^2}^2 + \| \Delta d(t) \|_{L^2}^2 + \int_{T_\varepsilon}^t (\| \Delta u(s) \|_{L^2}^2 + \| \nabla \Delta d(s) \|_{L^2}^2) \, ds \nonumber\\
&\quad \leq (\| \nabla u(T_\varepsilon) \|_{L^2}^2 + \| \Delta d(T_\varepsilon) \|_{L^2}^2+1)\exp \Bigl\{ C_* \int_{T_\varepsilon}^t \Big( 1 + \frac{\| \nabla_h u^h \|_{\dot{B}_{\infty, \infty}^0} + \| \nabla d \|_{\dot{B}_{\infty, \infty}^0}^2}{\sqrt{1 + \log(1 + \| \nabla u \|_{\dot{B}_{\infty, \infty}^0} + \| \nabla d \|_{\dot{B}_{\infty, \infty}^0})}} \Big) \nonumber\\
&\qquad \times \log(1 + \mathcal{Y}(t))  ds \Bigr\} \nonumber\\
&\quad \leq (\| \nabla u(T_\varepsilon) \|_{L^2}^2 + \| \Delta d(T_\varepsilon) \|_{L^2}^2+1) \exp \left\{ C(T_* - T_\varepsilon) + C_* \epsilon \log(1 + \mathcal{Y}(t)) \right\} \nonumber\\
&\quad \leq C_0 C(T_*) \exp \left\{ C_* \epsilon \log(1 + \mathcal{Y}(t)) \right\} \nonumber\\
&\quad \leq C_0 C(T_*)(1 + \mathcal{Y}(t))^{C_* \epsilon},
\end{align}
where $C_0$ is a positive constant depending on $ \|\nabla u(T_\varepsilon)\|_{L^2}^2$ and $\|\Delta d(T_\varepsilon)\|_{L^2}^2$, while $C(T_*) $ is a positive constant depending on the maximal existence time $ T_* $.
\smallbreak

\textit{Step 3. The $L^2 $ estimates of  $\nabla \Delta u $ and $\Delta^2 d$.} To derive the desired $L^2 $ bounds of  $\nabla \Delta u$ and $\Delta^2 d$, proceed exactly as \eqref{l2 bound of nabla u and delta d2}, we obtain
\begin{align}\label{l2 bound of nabla delta u and delta^2 d}
\frac{1}{2} \frac{d}{dt} &(\|\nabla\Delta u\|_{L^2}^2 + \|\Delta^2 d\|_{L^2}^2) + \|\Delta^2 u\|_{L^2}^2 + \|\nabla \Delta^2 d\|_{L^2}^2 \nonumber\\
&=- \int_{\mathbb{R}^3} \nabla \Delta (u \cdot \nabla u) \cdot \nabla \Delta u \, dx - \int_{\mathbb{R}^3} \nabla \Delta (\nabla d \cdot \Delta d) \cdot \nabla \Delta u \, dx \nonumber\\
&\quad-\int_{\mathbb{R}^3} \Delta^2 (u \cdot \nabla d) \cdot \Delta^2 d \, dx + \int_{\mathbb{R}^3} \Delta^2 (|\nabla d|^2 d) \cdot \Delta^2 d \, dx \nonumber\\
&\quad-\int_{\mathbb{R}^3} \Delta^2 (d\times\Delta d) \cdot \Delta^2 d  dx- \int_{\mathbb{R}^3} \Delta^2 (d\times(V\cdot\nabla d+\nabla\times d)) \cdot \Delta^2 d dx\nonumber\\
&\quad-\int_{\mathbb{R}^3}\Delta^2 (d\times (d\times(V\cdot\nabla d+\nabla\times d)))\cdot\Delta^2 d dx\nonumber\\
&:=J_1 + J_2 + J_3 + J_4+J_5+J_6+J_7.
\end{align}
For the term $J_1 $, applying $ \nabla \cdot u = 0 $ and the commutator estimate \eqref{commutator estimate}, we have
\begin{align}\label{estimate of J_1}
J_1 &= - \int_{\mathbb{R}^3} [\nabla \Delta, u \cdot \nabla] u \cdot \nabla \Delta u dx \nonumber\\
&\leq \|[\nabla \Delta, u \cdot \nabla] u\|_{L^{\frac{4}{3}}} \|\nabla \Delta u\|_{L^4} \nonumber\\
&\leq C (\|\nabla u\|_{L^2} \|\nabla \Delta u\|_{L^4} + \|\nabla \Delta u\|_{L^4} \|\nabla u\|_{L^2}) \|\nabla \Delta u\|_{L^4} \nonumber\\
&\leq C \|\nabla u\|_{L^2} \|\nabla \Delta u\|_{L^4}^2 \nonumber\\
&\leq C \|\nabla u\|_{L^2} \|\nabla u\|_{L^2}^{\frac{1}{6}} \|\Delta^2 u\|_{L^2}^{\frac{11}{6}} \nonumber\\
&\leq\frac{1}{6} \|\Delta^2 u\|_{L^2}^2+ C \|\nabla u\|_{L^2}^{14},
\end{align}
where we have used the following Gagliardo-Nirenberg inequality:
\begin{align*}
\|\nabla \Delta u\|_{L^4} \leq C \|\nabla u\|_{L^2}^{\frac{1}{12}} \|\Delta^2 u\|_{L^2}^{\frac{11}{12}}.
\end{align*}
For the terms $J_2$ and $J_3$, using the product estimate \eqref{product estimate}, the commutator estimate \eqref{commutator estimate} and the fact $|d| = 1$, we have
\begin{align}\label{estimate of J_2}
J_2 & \leq \| \Delta(\nabla d \Delta d) \|_{L^2} \| \Delta^2 u \|_{L^2} \nonumber\\
&\leq (\|\nabla d\|_{L^4} \| \Delta^2 d\|_{L^4} + \|\nabla \Delta d\|_{L^4} \| \Delta d\|_{L^4}) \| \Delta^2 u \|_{L^2} \nonumber\\
&\leq  \frac{1}{6} \|\Delta^2 u\|_{L^2}^2+C \|\nabla d\|_{L^4}^2 \| \Delta^2 d\|_{L^4}^2 + C \| \Delta d\|_{L^4}^2\|\nabla \Delta d\|_{L^4}^2   \nonumber\\
&\leq  \frac{1}{6} \|\Delta^2 u\|_{L^2}^2+C \|d\|_{L^\infty} \| \Delta d\|_{L^2}^{\frac{7}{6}} \| \nabla \Delta^2 d\|_{L^2}^{\frac{11}{6}}
+ C \| \Delta d\|_{L^2}^{\frac{7}{3}} \| \nabla \Delta^2 d\|_{L^2}^{\frac{5}{3}} \nonumber\\
&\leq  \frac{1}{6} \|\Delta^2 u \|_{L^2}^2+\frac{1}{12} \| \nabla \Delta^2 d \|_{L^2}^2 +C \| \Delta d \|_{L^2}^{14};
\end{align}
\begin{align}\label{estimate of J_3}
J_3 &= - \int_{\mathbb{R}^3} [\Delta^2, u \cdot \nabla] d \cdot \Delta^2 d dx \nonumber\\
&\leq \|[\Delta^2, u \cdot \nabla] d\|_{L^{\frac{4}{3}}} \| \Delta^2 d \|_{L^4} \nonumber\\
&\leq (\|\nabla u\|_{L^2} \| \Delta^2 d \|_{L^4} + \|\nabla d\|_{L^4} \| \Delta^2 u \|_{L^2}) \| \Delta^2 d \|_{L^4} \nonumber\\
&\leq \frac{1}{6} \| \Delta^2 u \|_{L^2}^2 +C \|\nabla u\|_{L^2} \| \Delta^2 d \|_{L^4}^2 + C \|\nabla d\|_{L^4}^2 \| \Delta^2 d \|_{L^4}^2  \nonumber\\
&\leq\frac{1}{6} \| \Delta^2 u \|_{L^2}^2+ C \|\nabla u\|_{L^2} \| \Delta^2 d \|_{L^2}^{\frac{1}{6}} \| \nabla \Delta^2 d \|_{L^2}^{\frac{11}{6}}
+C \|d\|_{L^\infty} \| \Delta d \|_{L^2}^{\frac{7}{6}} \| \nabla \Delta^2 d \|_{L^2}^{\frac{11}{6}} \nonumber\\
&\leq  \frac{1}{6} \| \Delta^2 u \|_{L^2}^2+ \frac{1}{12} \| \nabla \Delta^2 d \|_{L^2}^2 + C \|\nabla u\|_{L^2}^{12} \| \Delta d \|_{L^2}^2 + C \| \Delta d \|_{L^2}^{14} \nonumber\\
&\leq  \frac{1}{6} \| \Delta^2 u \|_{L^2}^2+\frac{1}{12} \| \nabla \Delta^2 d \|_{L^2}^2 + C \|\nabla u\|_{L^2}^{14} + C \| \Delta d \|_{L^2}^{14},
\end{align}
where we have used the following Gagliardo-Nirenberg inequalities:
\begin{align*}
&\|\nabla d\|_{L^4} \leq C \|d\|_{L^\infty}^{\frac{1}{2}} \|\Delta d\|_{L^2}^{\frac{1}{2}}, \quad\quad\quad \|\Delta d\|_{L^4} \leq C \|\Delta d\|_{L^2}^{\frac{3}{4}} \|\nabla \Delta^2 d\|_{L^2}^{\frac{1}{4}}, \\
&\|\nabla \Delta d\|_{L^4} \leq C \|\Delta d\|_{L^2}^{\frac{5}{12}} \|\nabla \Delta^2 d\|_{L^2}^{\frac{7}{12}}, \quad \|\Delta^2 d\|_{L^4} \leq C \|\Delta d\|_{L^2}^{\frac{1}{12}} \|\nabla \Delta^2 d\|_{L^2}^{\frac{11}{12}}.
\end{align*}
For the terms $J_4$ and $J_5$,  applying the fact $ |\nabla d|^2 = -d \cdot \Delta d $ and the product estimate \eqref{product estimate}, we get
\begin{align}\label{estimate of J_4}
J_4 & = -\int_{\mathbb{R}^3} \nabla \Delta(|\nabla d|^2 d) \cdot (\nabla \Delta^2 d) \, dx \nonumber\\
&\leq \|\nabla\Delta(|\nabla d|^2 d)\|_{L^2}\|\nabla\Delta^2 d\|_{L^2} \nonumber\\
&\leq C\Big( \|d\|_{L^\infty}\|\nabla^2 d\|_{L^4}\|\nabla\Delta d\|_{L^4}
+\|d\|_{L^\infty}\|\nabla d\|_{L^4}\|\Delta^2 d\|_{L^4} \nonumber\\
&\quad+\|\Delta d\|_{L^2}\|\nabla\Delta d\|_{L^2}^2
+\|\Delta d\|_{L^2}^2\|\Delta^2 d\|_{L^2}\Big)\|\nabla\Delta^2 d\|_{L^2} \nonumber\\
&\leq C\Big( \|\Delta d\|_{L^2}^{\frac{7}{6}}\|\nabla\Delta^2 d\|_{L^2}^{\frac{5}{6}}
+\|\Delta d\|_{L^2}^{\frac{7}{12}}\|\nabla\Delta^2 d\|_{L^2}^{\frac{11}{12}}
+\|\Delta d\|_{L^2}^{\frac{7}{3}}\|\nabla\Delta^2 d\|_{L^2}^{\frac{2}{3}}\Big)\|\nabla\Delta^2 d\|_{L^2} \nonumber\\
&\leq \frac{1}{12}\|\nabla\Delta^2 d\|_{L^2}^2+C\|\Delta d\|_{L^2}^{14}.
\end{align}
\begin{align}\label{estimate of J_5}
J_5&=\int_{\mathbb{R}^3}  \nabla\Delta (d\times\Delta d) \cdot  \nabla\Delta^2 d  dx\nonumber\\
&=\int_{\mathbb{R}^3}  (4\Delta d\times\nabla \Delta d+3\nabla d\times\Delta^2 d+d\times\nabla\Delta^2 d )\cdot  \nabla\Delta^2 d  dx\nonumber\\
&\leq C(\|\nabla d\|_{L^4}\|\Delta^2 d\|_{L^4}+\|\Delta d\|_{L^4}\|\nabla\Delta d\|_{L^4})\|\nabla\Delta^2 d\|_{L^2}\nonumber\\
&\leq C( \| \Delta d \|_{L^2}^{\frac{7}{12}} \| \nabla \Delta^2 d \|_{L^2}^{\frac{11}{12}} + \| \Delta d \|_{L^2}^{\frac{7}{6}} \| \nabla \Delta^2 d \|_{L^2}^{\frac{5}{6}}) \| \nabla \Delta^2 d \|_{L^2} \nonumber\\
&\leq\frac{1}{12} \| \nabla \Delta^2 d \|_{L^2}^2 +C \| \Delta d \|_{L^2}^{14},
\end{align}
where we have used the fact that
\begin{align*}
\int_{\mathbb{R}^3}  (d\times  \nabla\Delta^2 d) \cdot  \nabla\Delta^2 d  dx=0.
\end{align*}
For the term $J_6$, applying the Leibniz' s rule and the fact $|d| = 1$, we obtain
\begin{align}\label{estimate of J_6}
J_6&=- \int_{\mathbb{R}^3} \Delta^2 (d\times(V\cdot\nabla d+\nabla\times d)) \cdot \Delta^2 d dx\nonumber\\
&=\int_{\mathbb{R}^3} \nabla\Delta (d\times(V\cdot\nabla d+\nabla\times d)) \cdot \nabla\Delta^2 d dx\nonumber\\
&=\int_{\mathbb{R}^3}\big(\nabla\Delta d \times (V \cdot \nabla d + \nabla \times d) + 3\Delta d \times (\nabla V \cdot \nabla d + V \cdot \Delta d + \nabla \times \nabla d) \nonumber\\
&\quad + 3\nabla d \times (\Delta V \cdot \nabla d + 2\nabla V \cdot \Delta d + V \cdot \nabla \Delta d + \nabla \times \Delta d) \nonumber\\
&\quad + d \times (\nabla\Delta V \cdot \nabla d + 3\Delta V \cdot \Delta d + 3\nabla V \cdot \nabla\Delta d + V \cdot \Delta^2 d + \nabla \times \nabla\Delta d)\big)\cdot \nabla\Delta^2 d dx\nonumber\\
&\leq C(\|(V,\nabla V,\Delta V,\nabla\Delta V)\|_{L^\infty} + 1) \big(\|\nabla d\|_{L^4}\|\nabla\Delta d\|_{L^4} + \|\nabla d\|_{L^4}\|\Delta d\|_{L^4}  + \|\Delta d\|_{L^4}^2 \nonumber\\
&\quad   + \|\nabla d\|_{L^4}^2  + \|d\|_{L^\infty}(\|\nabla d\|_{L^4}^2 +\|\Delta d\|_{L^4}^2 +\|\nabla\Delta d\|_{L^2}+\|\Delta^2 d\|_{L^2})\big) \|\nabla\Delta^2 d\|_{L^2} \nonumber\\
&\leq C\|\nabla\Delta^2 d\|_{L^2} \big(\| \Delta d \|_{L^2}^{\frac{11}{12}} \| \nabla \Delta^2 d \|_{L^2}^{\frac{7}{12}}+\| \Delta d \|_{L^2}^{\frac{5}{4}} \| \nabla \Delta^2 d \|_{L^2}^{\frac{1}{4}}+\| \Delta d \|_{L^2}^{\frac{2}{3}} \| \nabla \Delta^2 d \|_{L^2}^{\frac{1}{2}} \nonumber\\
&\quad+\| \Delta d \|_{L^2}+\|\Delta d\|_{L^2}^{\frac{2}{3}} \|\nabla \Delta^2 d\|_{L^2}^{\frac{1}{3}}+\|\Delta d\|_{L^2}^{\frac{1}{3}} \|\nabla \Delta^2 d\|_{L^2}^{\frac{2}{3}}\big)\nonumber\\
&\leq \frac{1}{12} \| \nabla \Delta^2 d \|_{L^2}^2+C (\| \Delta d \|_{L^2}^{\frac{22}{5}}+\| \Delta d \|_{L^2}^{\frac{10}{3}}+\| \Delta d \|_{L^2}^{\frac{8}{3}}+\| \Delta d \|_{L^2}^2).
\end{align}
Similarly, we can bound the term $J_7$ as
\begin{align}\label{estimate of J_7}
J_7&=\int_{\mathbb{R}^3} \nabla\Delta \big(d\times (d\times(V\cdot\nabla d+\nabla\times d))\big)\cdot \nabla\Delta^2 d dx\nonumber\\
&=\int_{\mathbb{R}^3}\big[\nabla\Delta d\times \big(d\times(V\cdot\nabla d+\nabla\times d)\big)+3\Delta d\times \nabla\big(d\times(V\cdot\nabla d+\nabla\times d)\big)\nonumber\\
&\quad+3\nabla d\times \Delta\big(d\times(V\cdot\nabla d+\nabla\times d)\big)+d\times\nabla\Delta\big(d\times(V\cdot\nabla d+\nabla\times d)\big)\big]\cdot\nabla\Delta^2 d dx\nonumber\\
&\leq C \big(\|(V,\nabla V,\Delta V,\nabla\Delta V)\|_{L^\infty} + 1\big) \big(\|\nabla d\|_{L^4}\|\nabla\Delta d\|_{L^4}+ \|\nabla d\|_{L^6}^2\|\Delta d\|_{L^6} + \|\nabla d\|_{L^4} \|\Delta d\|_{L^4}  \nonumber\\
&\quad+\|\nabla d\|_{L^4}^2+\|\Delta d\|_{L^4}^2+\|\nabla d\|_{L^6}^3+ \|d\|_{L^\infty}\|\nabla d\|_{L^4}^2 +\|d\|_{L^\infty}\|\Delta d\|_{L^4}^2 \nonumber\\
&\quad+ \|d\|_{L^\infty}\|\nabla\Delta d\|_{L^2}+\|d\|_{L^\infty}\|\Delta^2 d\|_{L^2}\big)\|\nabla\Delta^2 d\|_{L^2} \nonumber\\
&\leq C\big(\|\nabla d\|_{L^4}\|\nabla\Delta d\|_{L^4} +\|\Delta d\|_{L^2}^2 \|\nabla\Delta d\|_{L^2} + \|\nabla d\|_{L^4} \|\Delta d\|_{L^4} \nonumber\\
&\quad+\|\Delta d\|_{L^2}^3+ \|\nabla d\|_{L^4}^2+\|\Delta d\|_{L^4}^2 + \|\nabla\Delta d\|_{L^2}+\|\Delta^2 d\|_{L^2}\big)\|\nabla\Delta^2 d\|_{L^2}  \nonumber\\
&\leq C\|\nabla\Delta^2 d\|_{L^2} \big(\| \Delta d \|_{L^2}^{\frac{11}{12}} \| \nabla \Delta^2 d \|_{L^2}^{\frac{7}{12}}+\| \Delta d \|_{L^2}^{\frac{5}{4}} \| \nabla \Delta^2 d \|_{L^2}^{\frac{1}{4}}+\| \Delta d \|_{L^2}^{\frac{8}{3}} \| \nabla \Delta^2 d \|_{L^2}^{\frac{1}{3}}\nonumber\\
&\quad+\| \Delta d \|_{L^2}^{\frac{2}{3}} \| \nabla \Delta^2 d \|_{L^2}^{\frac{1}{2}}+\| \Delta d \|_{L^2}^3+\| \Delta d \|_{L^2}+\|\Delta d\|_{L^2}^{\frac{2}{3}} \|\nabla \Delta^2 d\|_{L^2}^{\frac{1}{3}}+\|\Delta d\|_{L^2}^{\frac{1}{3}} \|\nabla \Delta^2 d\|_{L^2}^{\frac{2}{3}}\big)\nonumber\\
&\leq \frac{1}{12} \| \nabla \Delta^2 d \|_{L^2}^2+C \big(\| \Delta d \|_{L^2}^8+\| \Delta d \|_{L^2}^6+\| \Delta d \|_{L^2}^{\frac{22}{5}}+\| \Delta d \|_{L^2}^{\frac{10}{3}}+\| \Delta d \|_{L^2}^{\frac{8}{3}}+\| \Delta d \|_{L^2}^2\big),
\end{align}
where we have used the following Gagliardo-Nirenberg inequalities and Sobolev embedding inequalities:
\begin{align*}
&\|\nabla \Delta d\|_{L^2} \leq C \|\Delta d\|_{L^2}^{\frac{2}{3}} \|\nabla \Delta^2 d\|_{L^2}^{\frac{1}{3}}, \quad \|\Delta^2 d\|_{L^2} \leq C \|\Delta d\|_{L^2}^{\frac{1}{3}} \|\nabla \Delta^2 d\|_{L^2}^{\frac{2}{3}}, \\
&\|\nabla d\|_{L^6}\leq C \| \Delta d \|_{L^2}, \qquad\qquad\qquad \|\Delta d\|_{L^6} \leq C \| \nabla\Delta d \|_{L^2}.
\end{align*}
Then taking estimates \eqref{estimate of J_1} -- \eqref{estimate of J_7} into \eqref{l2 bound of nabla delta u and delta^2 d}, and combining \eqref{l2 bound of nabla u and delta d2} yields
\begin{align}\label{l2 bound of nabla d7}
\frac{d}{dt}&(1+\|\nabla\Delta u\|_{L^2}^2 + \|\Delta^2 d\|_{L^2}^2) + \|\Delta^2 u\|_{L^2}^2 + \|\nabla\Delta^2 d\|_{L^2}^2 \nonumber\\
&\leq C\big(\|\nabla u\|_{L^2}^{14} + \|\Delta d\|_{L^2}^{14}+\| \Delta d \|_{L^2}^8+\| \Delta d \|_{L^2}^6+\| \Delta d \|_{L^2}^{\frac{22}{5}}+\| \Delta d \|_{L^2}^{\frac{10}{3}}+\| \Delta d \|_{L^2}^{\frac{8}{3}}+\| \Delta d \|_{L^2}^2\big)\nonumber\\
&\leq C\big[(\|\nabla u\|_{L^2}^{14} + \|\Delta d\|_{L^2}^{14})+(\|\nabla u\|_{L^2}^{8} + \|\Delta d\|_{L^2}^{8})+(\|\nabla u\|_{L^2}^{6} + \|\Delta d\|_{L^2}^{6})+(\|\nabla u\|_{L^2}^{\frac{22}{5}} \nonumber\\
&+ \|\Delta d\|_{L^2}^{\frac{22}{5}})+(\|\nabla u\|_{L^2}^{\frac{10}{3}} + \|\Delta d\|_{L^2}^{\frac{10}{3}})+(\|\nabla u\|_{L^2}^{\frac{8}{3}} + \|\Delta d\|_{L^2}^{\frac{8}{3}})+(\|\nabla u\|_{L^2}^{2} + \|\Delta d\|_{L^2}^{2})\big]\nonumber\\
&\leq C C_0 C(T_*)(1 + \mathcal{Y}(t))^{7C_* \epsilon}.
\end{align}
Integrating the above inequality \eqref{l2 bound of nabla d7} from $T_{\varepsilon}$ to $t$ and choosing $\epsilon = \frac{1}{7C_*}$, we obtain
\begin{align*}
&(1+\|\nabla\Delta u(t)\|_{L^2}^2 + \|\Delta^2 d(t)\|_{L^2}^2) + \int_{T_{\varepsilon}}^t (\|\Delta^2 u\|_{L^2}^2 + \|\nabla\Delta^2 d\|_{L^2}^2)d\tau \nonumber\\
&\leq 1 + \|\nabla\Delta u(T_{\varepsilon})\|_{L^2}^2 + \|\Delta^2 d(T_{\varepsilon})\|_{L^2}^2 + \int_{T_{\varepsilon}}^t CC_0 C(T_*)(1 + \mathcal{Y}(\tau))^{7C_* \epsilon}d\tau \nonumber\\
&= 1 + \|\nabla\Delta u(T_{\varepsilon})\|_{L^2}^2 + \|\Delta^2 d(T_{\varepsilon})\|_{L^2}^2 + \int_{T_{\varepsilon}}^t CC_0 C(T_*)(1 + \mathcal{Y}(\tau))d\tau,
\end{align*}
which implies that
\begin{align}\label{l2 bound of delta^2 d0}
&(1 +\mathcal{Y}(t)) + \int_{T_{\varepsilon}}^t (\|\Delta^2 u\|_{L^2}^2 + \|\nabla\Delta^2 d\|_{L^2}^2)d\tau \nonumber\\
&\leq 1 + \|\nabla\Delta u(T_{\varepsilon})\|_{L^2}^2 + \| \Delta^2 d(T_{\varepsilon})\|_{L^2}^2 + \int_{T_{\varepsilon}}^t CC_0 C(T_*)(1 + \mathcal{Y}(\tau))d\tau.
\end{align}
Hence, applying  Gronwall's inequality to \eqref{l2 bound of delta^2 d0}, we obtain
\begin{align*}
&(1 + \mathcal{Y}(t)) + \int_{T_{\varepsilon}}^t (\|\Delta^2 u\|_{L^2}^2 + \|\nabla\Delta^2 d\|_{L^2}^2)d\tau \nonumber\\
&\leq (1 + \|\nabla\Delta u(T_{\varepsilon})\|_{L^2}^2 + \| \Delta^2 d(T_{\varepsilon})\|_{L^2}^2) \exp \left\{C C_0 C(T_*)(T_* - T_{\varepsilon})\right\},
\end{align*}
which leads to the truth of inequality \eqref{bound of nable delta u and delta^2 d}. We complete the proof of Theorem \ref{th1.2}.

\section{The proof of Theorem \ref{th1.4}}
Similarly, we prove Theorem \ref{th1.4} by contradiction. If the condition \eqref{second logarithmically improved blow-up criteria for NSLL}  does not hold, then
there exists a constant $M>0$ such that for some $0\leq r\leq 1$,
\begin{equation}\label{contradiction condition 2}
\int_{0}^{T_{*}} \frac{\|\nabla_h u^h\|_{\dot{B}^{-r}_{\infty,\infty}}^{\frac{4}{3-2r}} + \|\nabla d\|^{2}_{\dot{B}^{0}_{\infty,\infty}}}{\sqrt{1 + \log(1 + \|\nabla u\|_{\dot{B}^{0}_{\infty,\infty}} + \|\nabla d\|_{\dot{B}^{0}_{\infty,\infty}})}} dt\leq M,
\end{equation}
then we can still prove that \eqref{bound of nable delta u and delta^2 d} holds, which implies that the solution $(u, d)$  can be extended beyond the time $T_{*}$, which contradicts to the maximality of $T_{*}$.
\smallbreak

Based on the condition \eqref{contradiction condition 2}, we apply interpolation inequality \eqref{interpolation inequality of Besov 2} to derive the bound of $\|\nabla u\|_{L^{2}}$ that
\begin{align}\label{l2 bound of nabla u2}
I_1 &\leq C \int_{\mathbb{R}^3} |\nabla_h u^h| |\nabla u|^2  dx \nonumber\\
&\leq C \|\nabla_h u^h\|_{L^4} \|\nabla u\|_{L^{\frac{8}{3}}}^2 \nonumber\\
&\leq C \|\nabla_h u^h\|_{\dot{B}^{-r}_{\infty,\infty}}^{\frac{1}{2}} \|\nabla_h u^h\|_{\dot{H}^{r}}^{\frac{1}{2}} \|\nabla u\|_{L^2}^{\frac{5}{4}} \|\Delta u\|_{L^2}^{\frac{3}{4}} \nonumber\\
&\leq C \|\nabla_h u^h\|_{\dot{B}^{-r}_{\infty,\infty}}^{\frac{1}{2}} \|\nabla_h u^h\|_{L^2}^{\frac{1-r}{2}} \|\Delta u\|_{L^2}^{\frac{r}{2}} \|\nabla u\|_{L^2}^{\frac{5}{4}} \|\Delta u\|_{L^2}^{\frac{3}{4}}\nonumber\\
&\leq C \|\nabla_h u^h\|_{\dot{B}^{-r}_{\infty,\infty}}^{\frac{1}{2}} \|\nabla u\|_{L^2}^{\frac{7-2r}{4}} \|\Delta u\|_{L^2}^{\frac{3+2r}{4}}\nonumber\\
&\leq \frac{1}{4} \|\Delta u\|_{L^2}^2+C \|\nabla_h u^h\|_{\dot{B}^{-r}_{\infty,\infty}}^{\frac{4}{5-2r}} \|\nabla u\|_{L^2}^{\frac{4}{5-2r}}\|\nabla u\|_{L^2}^2\nonumber\\
&\leq \frac{1}{4} \|\Delta u\|_{L^2}^2+C (\|\nabla_h u^h\|_{\dot{B}^{-r}_{\infty,\infty}}^{\frac{4}{3-2r}}+\|\nabla u\|_{L^2}^2) \|\nabla u\|_{L^2}^2\nonumber\\
&\leq \frac{1}{4} \|\Delta u\|_{L^2}^2+C \Big( \|\nabla u\|_{L^2}^2 + \frac{\|\nabla_h u^h\|_{\dot{B}^{-r}_{\infty,\infty}}^{\frac{4}{3-2r}}}{\sqrt{1 + \log(1 + \|\nabla u\|_{\dot{B}^{0}_{\infty,\infty}} + \|\nabla d\|_{\dot{B}^{0}_{\infty,\infty}})}} \Big)\nonumber\\
&\quad\times\log(1 + \|\nabla \Delta u\|_{L^2} + \|\Delta^2 d\|_{L^2}) \|\nabla u\|_{L^2}^2,
\end{align}
where we have used the following Gagliardo-Nirenberg inequality:
\begin{align*}
\| \nabla_h u^h \|_{H^r} \leq C \| \nabla u \|_{L^2}^{1-r} \| \Delta u \|_{L^2}^{r}.
\end{align*}
Taking \eqref{l2 bound of nabla u2}, \eqref{estimate of I_2 + I_3}-- \eqref{estimate of I_7} into \eqref{l2 bound of nabla u and delta d}, we find that
\begin{align}\label{estimate of nabla nable u and delta d2}
&\quad\frac{d}{dt} ( \| \nabla u \|_{L^2}^2 + \| \Delta d \|_{L^2}^2 ) + \| \Delta u \|_{L^2}^2 + \| \nabla \Delta d \|_{L^2}^2 \nonumber\\
&\leq C_*  \Big( \|\nabla u\|_{L^2}^2 + \frac{\|\nabla_h u^h\|_{\dot{B}^{-r}_{\infty,\infty}}^{\frac{4}{3-2r}}+ \|\nabla d\|^{2}_{\dot{B}^{0}_{\infty,\infty}}}{\sqrt{1 + \log(1 + \|\nabla u\|_{\dot{B}^{0}_{\infty,\infty}} + \|\nabla d\|_{\dot{B}^{0}_{\infty,\infty}})}} \Big)\log(1 + \| \nabla \Delta u \|_{L^2} ^2+ \| \Delta^2 d \|_{L^2}^2) \nonumber\\
&\quad \times ( \| \nabla u \|_{L^2}^2 + \| \Delta d \|_{L^2}^2 +1 ).
\end{align}
Under the condition \eqref{contradiction condition 2}, using \eqref{estimate of u and nabla d}, one deduces that for any small
constant $\varepsilon>0$, there exists $T_{\varepsilon}<T_*$ such that
\begin{equation*}
\int_{T_{\varepsilon}}^{T_*} \|\nabla u\|_{L^2}^2 + \frac{\|\nabla_h u^h\|_{\dot{B}^{-r}_{\infty,\infty}}^{\frac{4}{3-2r}}+ \|\nabla d\|^{2}_{\dot{B}^{0}_{\infty,\infty}}}{\sqrt{1 + \log(1 + \|\nabla u\|_{\dot{B}^{0}_{\infty,\infty}} + \|\nabla d\|_{\dot{B}^{0}_{\infty,\infty}})}}dt<\varepsilon.
\end{equation*}
Since the function $\mathcal{Y}(t)$ is nondecreasing, one can apply the Gronwall inequality  to \eqref{estimate of nabla nable u and delta d2} in the interval $[T_{\varepsilon}, t]$ to obtain that
\begin{align}\label{l2 bound of nabla u and delta d3}
&\| \nabla u(t) \|_{L^2}^2 + \| \Delta d(t) \|_{L^2}^2 + \int_{T_\varepsilon}^t (\| \Delta u(s) \|_{L^2}^2 + \| \nabla \Delta d(s) \|_{L^2}^2) \, ds \nonumber\\
&\quad \leq (\| \nabla u(T_\varepsilon) \|_{L^2}^2 + \| \Delta d(T_\varepsilon) \|_{L^2}^2+1)\exp \Bigl\{ C_* \int_{T_\varepsilon}^t \Big(\|\nabla u\|_{L^2}^2 + \frac{\|\nabla_h u^h\|_{\dot{B}^{-r}_{\infty,\infty}}^{\frac{4}{3-2r}}+ \|\nabla d\|^{2}_{\dot{B}^{0}_{\infty,\infty}}}{\sqrt{1 + \log(1 + \|\nabla u\|_{\dot{B}^{0}_{\infty,\infty}} + \|\nabla d\|_{\dot{B}^{0}_{\infty,\infty}})}} \Big) \nonumber\\
&\qquad \times \log(1 + \mathcal{Y}(t))  ds \Bigr\} \nonumber\\
&\quad \leq (\| \nabla u(T_\varepsilon) \|_{L^2}^2 + \| \Delta d(T_\varepsilon) \|_{L^2}^2+1) \exp \left\{C_*\varepsilon \log(1 + \mathcal{Y}(t)) \right\} \nonumber\\
&\quad \leq C_0 C(T_*) \exp \left\{ C_*\varepsilon \log(1 + \mathcal{Y}(t)) \right\} \nonumber\\
&\quad \leq C_0 C(T_*)(1 + \mathcal{Y}(t))^{C_* \varepsilon}.
\end{align}
Once  \eqref{l2 bound of nabla u and delta d3} has been established, the remainder of the argument proceeds exactly as in the proof of Theorem  \ref{th1.2}. In particular, repeating the higher-order energy estimates leading to \eqref{l2 bound of nabla d7}--\eqref{l2 bound of delta^2 d0} yields \eqref{bound of nable delta u and delta^2 d}. We therefore omit the repetitive details. This completes the proof of Theorem \ref{th1.4}.
\bigskip

\noindent \textbf{Acknowledgements.}
This work was partially supported by the National Natural Science Foundation of China (Grant No. 12361034) and the Natural Science Foundation of Shaanxi Province (Grant No. 2026JC-YBMS-0014).
\vskip.2cm

\noindent \textbf{Data Availability Statement} Data sharing is not applicable to this article, as no datasets were generated or analyzed during the current study.
\vskip.2cm

\noindent \textbf{Declarations}
\vskip.2cm

\noindent \textbf{Conflict of interest.} The authors declare that they have no conflicts of interest relevant to this work.
\vskip.2cm


\end{document}